\documentclass[12pt,a4paper]{amsart}

\usepackage[utf8]{inputenc}
\usepackage[T1]{fontenc}
\usepackage{amsmath,amssymb,amsthm,mathtools}
\usepackage{enumitem}
\usepackage[margin=2.6cm]{geometry}
\usepackage{graphicx}
\usepackage{hyperref}
\theoremstyle{plain}
\newtheorem{theorem}{Theorem}[section]
\newtheorem{lemma}[theorem]{Lemma}
\newtheorem{proposition}[theorem]{Proposition}
\newtheorem{corollary}[theorem]{Corollary}
\theoremstyle{definition}
\newtheorem{definition}[theorem]{Definition}
\theoremstyle{remark}
\newtheorem{remark}[theorem]{Remark}

\newcommand{\R}{\mathbb{R}}
\newcommand{\eps}{\varepsilon}
\newcommand{\spt}{\operatorname{spt}}
\newcommand{\cb}[2]{\overline{B}(#1,#2)}   % closed ball
\newcommand{\dimL}{\dim_{\mathrm{L}}}
\newcommand{\ldimth}{\underline{\dim}_{\theta}}
\newcommand{\udimth}{\overline{\dim}_{\theta}}
\newcommand{\ldimm}{\underline{\dim}^{m}_{\theta}}
\newcommand{\udimm}{\overline{\dim}^{m}_{\theta}}
\newcommand{\Capac}{\operatorname{Cap}}
\newcommand{\Bd}{\mathcal{B}}              % the bound function
\newcommand{\Hyp}{\mathcal{H}}
\newcommand{\anc}{\mathrm{a}}              % ancestor
\newcommand{\Desc}{\mathcal{D}}            % descendants
\newcommand{\Ch}{\mathcal{C}}              % children

\title[Intermediate dimensions of orthogonal projections]{Lower dimension influences the box and intermediate dimensions of orthogonal projections.}
\author{Nicolas Angelini}
\address{Department of Mathematics, Universit\`a degli Studi di Trento. Trento, Italy.}
\address{Departamento de Matem\'atica, FCFMyN, Universidad Nacional de San Luis, Argentina.}
\email{nicolas.angelini@unitn.it}


\begin{document}

\begin{abstract}
The Falconer--Howroyd lower bound for the packing and box dimensions of
orthogonal projections is sharp and attained by sets of Hausdorff dimension
zero. Falconer and Mattila showed that, for sets, positive Hausdorff dimension
does not improve it, suggested that some uniformity is needed, and obtained a
sharp improvement for measures in terms of their Hausdorff and packing
dimensions. We show that, for the box and intermediate dimensions of sets, this
uniformity is provided by the lower dimension. Let $E\subset\mathbb{R}^d$ be
compact, let $\theta\in(0,1]$ and $1\le m<d$, and suppose that
$\dim_{\mathrm L}E<m$. Then for almost every $m$-dimensional subspace $V$,
\[
\overline{\dim}_\theta P_V E\;\ge\;
\frac{\overline{\dim}_\theta E\,\bigl(1-\dim_{\mathrm L}E/d\bigr)}
{1+(1/m-1/d)\,\overline{\dim}_\theta E-\dim_{\mathrm L}E/m},
\]
and the same holds for the lower intermediate dimension. For $\theta=1$ this
strictly improves the Falconer--Howroyd bound for the box dimensions whenever
$\dim_{\mathrm L}E>0$ and the corresponding box dimension of $E$ is smaller
than $d$. We show that for packing dimension the same bound holds for compact
sets that are homogeneous for the upper box dimension, but not in general.

The main tool, of independent interest, is a two-scale Frostman lemma. If
$0\le s<t<\underline{\dim}_\theta E$, with $s=0$ or $s<\dim_{\mathrm L}E$,
then for every sufficiently small $\delta>0$ there is a probability measure
$\mu$ supported on $E$ such that $\mu(B(z,r))\le c\,r^{t}$ for
$\delta^{1/\theta}\le r\le\delta$ and
$\mu(B(z,r))\le c\,\delta^{(t-s)/\theta}r^{s}$ for $0<r<\delta^{1/\theta}$,
with $c$ independent of $\delta$; if only $t<\overline{\dim}_\theta E$, such
measures exist for arbitrarily small $\delta$. We also show that the lower
dimension cannot be replaced by the Hausdorff dimension, that is, the Frostman
lemmas for Hausdorff and for intermediate dimensions cannot, in general, be
combined into one measure.
\end{abstract}
\maketitle
% =====================================================================
\section{Introduction}\label{sec:intro}

\subsection{Projections and the problem of Falconer and Mattila}\label{sub:background}

For integers $1\le m<d$ let $G(d,m)$ be the Grassmannian of $m$-dimensional linear subspaces of $\R^d$, endowed with its invariant probability measure $\gamma_{d,m}$, and for $V\in G(d,m)$ let $P_V$ be the orthogonal projection onto $V$.
Marstrand's projection theorem~\cite{Ma}, in the generality of Mattila~\cite{Mat}, states that for every Borel set $E\subset\R^d$
\begin{equation}\label{eq:marstrand}
\dim_H P_VE=\min\{\dim_HE,\,m\}\qquad\text{for }\gamma_{d,m}\text{-almost every }V\in G(d,m).
\end{equation}
For the packing and box dimensions the analogue of~\eqref{eq:marstrand} fails. Falconer and Howroyd~\cite{FH} proved that, for almost every $V$,
\begin{equation}\label{eq:FH}
\frac{\dim_PE}{1+\big(\frac1m-\frac1d\big)\dim_PE}\ \le\ \dim_PP_VE\ \le\ \min\{\dim_PE,\,m\},
\end{equation}
and that the same bounds hold for the lower and upper box dimensions. These lower bounds are sharp: see \cite[Example~1]{FH} for the box dimensions, and \cite[Example~2]{FH} for the packing dimension.

The sets in these examples have Hausdorff dimension zero, which suggests that the loss of dimension allowed by~\eqref{eq:FH} is caused by sets that are very thin at small scales. Falconer and Howroyd asked for the best lower bound for $\dim_PP_VE$ in terms of both $\dim_HE$ and $\dim_PE$~\cite[Section~4]{FH}, and Falconer and Mattila~\cite{FM} showed that, for sets, positive Hausdorff dimension does not improve~\eqref{eq:FH}. Let $E_1$ be a set with $0=\dim_HE_1<\dim_PE_1=t$ attaining the lower bound in~\eqref{eq:FH}, and let $E_2$ satisfy $\dim_HE_2=\dim_PE_2=t/(1+(\frac1m-\frac1d)t)$. Then $E=E_1\cup E_2$ has $\dim_PE=t$, while for almost every $V$
\[
\dim_HE=\dim_HP_VE=\dim_PP_VE=\frac{t}{1+(\frac1m-\frac1d)t},
\]
so the lower bound in~\eqref{eq:FH} is still attained although $\dim_HE>0$.

The example shows why the hypothesis $\dim_HE>0$ does not help. Since $\dim_H(E_1\cup E_2)=\max\{\dim_HE_1,\dim_HE_2\}$, the hypothesis is satisfied as soon as \emph{some part} of $E$ is large, while the drop of dimension under projection is produced by \emph{another part} of $E$, which $\dim_HE$ does not see. Falconer and Mattila concluded that an improvement of~\eqref{eq:FH} requires some uniformity: the information on the size of $E$ at small scales must hold at every point of $E$, and not only on a part of it. They obtained this uniformity by working with measures instead of sets. For a Borel probability measure $\mu$ on $\R^d$, let $\dim_H\mu$ and $\dim_P\mu$ be the infima of $\dim_HA$ and $\dim_PA$ over Borel sets $A$ with $\mu(A)>0$, and let $P_V\mu=\mu\circ P_V^{-1}$. Being an infimum over all sets of positive measure, $\dim_H\mu$ is governed by the thinnest parts of $\mu$: it is the essential infimum of the lower local dimension of $\mu$, so a lower bound for $\dim_H\mu$ is a lower bound for the local dimension of $\mu$ at $\mu$-almost every point. Falconer and Mattila proved that if $\dim_H\mu\le m$, then for almost every $V$
\begin{equation}\label{eq:FM}
\dim_P(P_V\mu)\ \ge\ \frac{\dim_P\mu\,\big(1-\frac1d\dim_H\mu\big)}{1+\big(\frac1m-\frac1d\big)\dim_P\mu-\frac1m\dim_H\mu}\,,
\end{equation}
see~\cite[Theorem~3.3]{FM}, and that this is the best possible lower bound in terms of $\dim_H\mu$ and $\dim_P\mu$. It reduces to the lower bound in~\eqref{eq:FH} if $\dim_H\mu=0$, and to $\dim_H\mu$ if $\dim_H\mu=\dim_P\mu\le m$ or $\dim_H\mu=m$; moreover, it is a nondecreasing function of $\dim_H\mu$.

For sets, uniform information \emph{from above} is known to influence the box and packing dimensions of projections: Falconer, Fraser and Shmerkin~\cite{FFS} obtained lower bounds in terms of the Assouad dimension and its variants, and showed, for instance, that the box and packing dimensions of $E$ are preserved under almost every projection if the (quasi-)Assouad dimension of $E$ is at most $m$. The problem raised by Falconer and Mattila asks instead for uniform information \emph{from below}.

For packing dimension of sets, the case of full dimension is completely
characterized in \cite{Ang26}. If $E\subset\mathbb{R}^d$ is analytic,
then $\dim_P P_V E=m$ for almost every $V$ if and only if
$m\le\lim_{\theta\to0}\dim_{P,\theta}E$, and otherwise
$\dim_P P_V E<m$ for almost every $V$
\cite[Theorem~8.4 and Example~6.3]{Ang26}. Here $\dim_{P,\theta}E$ is
the supremum of the packing intermediate dimensions
$\dim_{P,\theta}\mu$ of the finite Borel measures $\mu$ with compact
support contained in $E$. The corresponding statement for measures is
\cite[Corollary~6.10(a)]{Ang26}.
The corresponding threshold for the intermediate and box dimensions
of images of compact sets was obtained in \cite[Corollary~3.5]{AM}.
For measures, the intermediate dimensions of projections, which for
$\theta=1$ are the Minkowski dimensions, were studied in
\cite{AMT26,ZZZZ26}. Both are preserved for almost every $V$ when the
quasi-Assouad dimension of $\mu$ is at most $m$
\cite[Corollary~1.2]{ZZZZ26}, and
$\min\{m,\lim_{\theta\to0}\dim_\theta\mu\}\le
\lim_{\theta\to0}\dim_\theta\mu_V$ for almost every $V$
\cite[Theorem~6.2]{AMT26}, \cite[Corollary~1.3]{ZZZZ26}.

\subsection{Uniformity for sets: the lower dimension}\label{sub:lower}

This paper follows the intuition of Falconer and Mattila. We show that, for the box dimensions and, more generally, for the intermediate dimensions of sets, the uniformity they called for is provided by the lower dimension, the notion dual to the Assouad dimension. For the packing dimension, in which the question was posed, the answer is more delicate; we return to it after stating our main result. Recall that $\dimL E$ is the supremum of the $\alpha\ge0$ for which there are $c,\rho>0$ with
\[
N_r\big(B(x,R)\cap E\big)\ge c\,\Big(\frac Rr\Big)^{\alpha}\qquad\text{for all }x\in E\text{ and }0<r<R<\rho
\]
(Definition~\ref{def:dimL}; see~\cite{Fr}). Whereas $\dim_HE$ is governed by the largest parts of $E$, $\dimL E$ is an infimum over all points of $E$ and all pairs of scales, and so it is governed by the thinnest parts of $E$. For compact sets $\dimL E\le\dim_HE$, and a compact set has positive lower dimension if and only if it is uniformly perfect \cite[Section~13.1.1]{Fr}. The lower dimension detects precisely the part of $E$ responsible for the drop of dimension in the example above: if $E_1$ and $E_2$ are compact and at positive distance, every ball centred in $E_1$ with radius smaller than $\operatorname{dist}(E_1,E_2)$ meets $E$ only in $E_1$, so that $\dimL E\le\dimL E_1\le\dim_HE_1=0$.

The intermediate dimensions $\ldimth$ and $\udimth$, $\theta\in(0,1]$, were introduced by Falconer, Fraser and Kempton~\cite{FFK}. They are defined by covering a set with sets whose diameters lie in the window $[\delta^{1/\theta},\delta]$ (Definition~\ref{def:dimtheta}); for $\theta=1$ they are the lower and upper box dimensions, and $\dim_HE\le\ldimth E\le\udimth E\le\overline{\dim}_BE$, so they interpolate between the Hausdorff and the box dimensions. Their behaviour under orthogonal projections was studied by Burrell, Falconer and Fraser~\cite{BFF}, who proved that for almost every $V$ the dimensions $\ldimth P_VE$ and $\udimth P_VE$ are given by dimension profiles defined through capacities (Theorem~\ref{thm:BFF} below). This reduces the problem of bounding them from below to the construction of measures on $E$ with small energy, and it is in this construction that the lower dimension enters.
Related results on projections and other images of compact sets, in terms of intermediate dimensions, were obtained by Angelini and Molter~\cite{AM}, and Banaji~\cite{Ba} used the Assouad and lower dimensions to obtain general lower bounds for the intermediate dimensions.
% TODO: check overlap with [AM] and with N. Angelini, "Packing intermediate dimensions of measures and applications" (arXiv, Oct. 2026) before submission.

\subsection{Main results}\label{sub:results}

\begin{definition}[The function $\Bd$]\label{def:B}
Let $0\le s\le t\le d$. Put
\[
\Bd(t,s):=\frac{t\,(1-s/d)}{1+(1/m-1/d)\,t-s/m}\quad\text{if } s<m,\qquad \Bd(t,s):=m\quad\text{if }s\ge m .
\]
(The denominator is positive; see Lemma~\ref{lem:B}.)
\end{definition}

\begin{theorem}[Main result]\label{thm:main}
Let $\theta\in(0,1]$, let $E\subset\R^d$ be compact and let $1\le m<d$. Then for $\gamma_{d,m}$-almost every $V\in G(d,m)$,
\[
\ldimth P_VE\ \ge\ \Bd\big(\ldimth E,\ \dimL E\big)
\qquad\text{and}\qquad
\udimth P_VE\ \ge\ \Bd\big(\udimth E,\ \dimL E\big).
\]
\end{theorem}

Thus, for the intermediate dimensions of sets, the bound of Falconer and Mattila holds with $\dimL E$ in the role of $\dim_H\mu$ and with $\ldimth E$, $\udimth E$ in the role of $\dim_P\mu$: once the information at small scales is imposed uniformly, the Falconer--Howroyd lower bound improves exactly as it does for measures. For $\theta=1$, Theorem~\ref{thm:main} gives, for almost every $V$,
\[
\underline{\dim}_BP_VE\ \ge\ \Bd\big(\underline{\dim}_BE,\ \dimL E\big)
\qquad\text{and}\qquad
\overline{\dim}_BP_VE\ \ge\ \Bd\big(\overline{\dim}_BE,\ \dimL E\big).
\]

For the packing dimension, the lower dimension of $E$ is not enough. Packing dimension is obtained from the upper box dimension by passing to countable covers, and, unlike $\dim_H\mu$, which does not decrease when $\mu$ is restricted to a set of positive measure, the lower dimension is not inherited by subsets. In Remark~\ref{rem:padding} we present a compact set $E$ with $\dimL E>0$ for which the lower bound in~\eqref{eq:FH} is still attained. What remains true is that the argument of Falconer and Howroyd transfers Theorem~\ref{thm:main} to sets that are homogeneous for the upper box dimension: if $E$ is compact and $\overline{\dim}_B(E\cap B(x,r))=\overline{\dim}_BE$ for all $x\in E$ and $r>0$, then
\[
\dim_PP_VE\ \ge\ \Bd\big(\dim_PE,\ \dimL E\big)\qquad\text{for almost every }V,
\]
see Corollary~\ref{cor:homogeneous}. For general compact sets $F\subset \mathbb{R}^d$, in Proposition~\ref{prop:packing} we show that there exists a constant depending only on $F$,  $t_F\leq \dim_P F$, such that 
$$\dim_P P_V F \geq \Bd\big(t_F,\ \dimL E\big),$$
for $\gamma_{n,m}-$almost every $V\in G(d,m)$.

The proof of Theorem~\ref{thm:main} rests on a Frostman-type lemma, and this is where the uniformity enters. For $t<\ldimth E$, the Frostman-type lemma for intermediate dimensions
\cite[Proposition~2.3]{FFK} provides, for suitable $r$, measures on $E$ with $\mu(B(z,u))\lesssim u^t$ for $r\le u\le r^\theta$, but gives no information below the scale $r$ beyond the trivial bound $\mu(B(z,u))\le\mu(B(z,r))\lesssim r^t$. The lower dimension allows us to add $s$-dimensional control below $r$, at every point and correctly normalised at the scale $r$. In the same spirit as the pair $(\dim_H\mu,\dim_P\mu)$ in~\eqref{eq:FM}, the resulting measures behave like $s$-dimensional measures at small scales and like $t$-dimensional measures at the scales of the window.

\begin{theorem}[Two-scale Frostman measures]\label{thm:frostman}
Let $\theta\in(0,1]$, let $E\subset\R^d$ be compact, and let $0\le s<t$ with either $s=0$ or $s<\dimL E$. Consider, for $r\in(0,1)$ and $\mu\in\mathcal M(E)$, the conditions: for every $z\in\R^d$,
\begin{align}
\mu\big(B(z,u)\big)&\le c\,r^{\,t-s}\,u^{s}, && 0<u<r,\tag{A1}\label{eq:A1}\\
\mu\big(B(z,u)\big)&\le c\,u^{t}, && r\le u\le r^{\theta}.\tag{A2}\label{eq:A2}
\end{align}
\begin{enumerate}[label=\textup{(\alph*)}]
\item If $t<\ldimth E$, there are $c>0$ and $r_0\in(0,1)$ such that for \emph{every} $r\in(0,r_0]$ there is $\mu_r\in\mathcal M(E)$ satisfying \eqref{eq:A1}--\eqref{eq:A2}.
\item If $t<\udimth E$, there is $c>0$ such that for every $r_0\in(0,1)$ there are $r\in(0,r_0)$ and $\mu_r\in\mathcal M(E)$ satisfying \eqref{eq:A1}--\eqref{eq:A2}.
\end{enumerate}
\end{theorem}

\begin{remark}\label{rem:frostmanH}
The lower dimension cannot be replaced by the Hausdorff dimension in Theorem~\ref{thm:frostman}, as the classical Frostman lemma might suggest. Let $\theta\in(0,1]$, let $F_p=\{0\}\cup\{n^{-p}:n\ge1\}\subset\R$, whose intermediate dimensions equal $\theta/(p+\theta)$~\cite[Proposition~3.1]{FFK}, and let $E:=F_p\cup E_2\subset\R^d$, where $E_2$ is a compact set with $\dim_HE_2=\overline{\dim}_BE_2=\tau>0$ and $p$ is so small that $\tau<\theta/(p+\theta)$. Then $\dim_HE=\tau$ and $\ldimth E\ge\theta/(p+\theta)$. Let $0<s<\tau<t<\theta/(p+\theta)$. If $\mu\in\mathcal M(E)$ satisfies~\eqref{eq:A1} and~\eqref{eq:A2} for some $c>0$ and $r\in(0,1)$, then $\mu$ has no atoms by~\eqref{eq:A1}, so that $\mu(F_p)=0$ and $\mu(E_2)=1$, and~\eqref{eq:A2} with $u=r$ gives $1=\mu(E_2)\le c\,r^{t}N_{r/2}(E_2)$, because each of the $N_{r/2}(E_2)$ sets of diameter at most $r/2$ covering $E_2$ is contained in an open ball of radius $r$ centred at one of its points. Since $t>\overline{\dim}_BE_2$, this fails for all sufficiently small $r$. Hence neither~(a) nor~(b) of Theorem~\ref{thm:frostman} holds with $\dim_HE$ in place of $\dimL E$.

The argument of Section~\ref{sec:proof-main} explains why: such a version of Theorem~\ref{thm:frostman} would give Theorem~\ref{thm:main} with $\dim_HE$ in place of $\dimL E$, and this fails for the box dimension version of the example of Falconer and Mattila in Section~\ref{sub:background}. Indeed, let $E_1$ be the countable compact set of~\cite[Example~1]{FH}, with box dimension $t_1\in(0,d)$ and projections of box dimension $\Bd(t_1,0)$ for almost every $V$, and let $E_2$ be a compact set with
$\dim_H E_2=\overline{\dim}_B E_2=\tau:=\mathcal{B}(t_1,0)$. Then $E=E_1\cup E_2$ satisfies, for almost every $V$,
\[
\overline{\dim}_BP_VE=\Bd(t_1,0)<\Bd(t_1,\tau)=\Bd\big(\overline{\dim}_BE,\ \dim_HE\big).
\]
\end{remark}

\subsection{Strategy and organization}\label{sub:strategy}

By Theorem~\ref{thm:BFF}, Theorem~\ref{thm:main} amounts to bounding from below the capacities that define the dimension profiles, which is done by exhibiting measures of small energy. We obtain them from Theorem~\ref{thm:frostman} and a kernel estimate at the scale $h=r^{\beta}$, with an exponent $\beta=\beta(t,s)$ chosen to balance the contributions of the different ranges of scales (Lemma~\ref{lem:B} and Proposition~\ref{prop:kernel}); the decay below the scale $r$ supplied by the lower dimension is what allows the kernel to be integrated at the smaller scale $h$.
Theorem~\ref{thm:frostman} is proved by a multiscale construction: nested maximal separated sets form a tree (Lemma~\ref{lem:tree}); mass is split downwards using the branching guaranteed by the lower dimension and truncated upwards so that no ball carries more than its allowed share (Lemma~\ref{lem:truncation}), and the minimal-mass hypothesis (Definition~\ref{def:H}) guarantees that the total mass stays bounded below.

Section~\ref{sec:prelim} collects definitions, the theorem of Burrell, Falconer and Fraser, and the statements, in terms of $\delta$, from which Theorem~\ref{thm:frostman} is deduced. Section~\ref{sec:proof-frostman} proves the two-scale Frostman lemma (Lemma~\ref{lem:main}), Section~\ref{sec:deduction} proves Proposition~\ref{prop:dimtheta} and Theorem~\ref{thm:frostman}.
Section~\ref{sec:proof-main} proves Theorem~\ref{thm:main}, and Section~\ref{sec:packing} deals with packing dimension.

% =====================================================================
\section{Preliminaries}\label{sec:prelim}

\subsection{Conventions and definitions}\label{sub:conventions}

Throughout, $E\subset\R^d$ is a nonempty compact set. For $U\subset\R^d$, $|U|$ denotes its diameter.
We write $B(x,r)=\{y:|x-y|<r\}$ and $\cb xr=\{y:|x-y|\le r\}$.
For a bounded set $F$ and $r>0$, $N_r(F)$ is the smallest number of sets of diameter at most $r$ needed to cover $F$.
$\mathcal M(E)$ denotes the set of Borel probability measures on $\R^d$ with support contained in $E$.
In everything concerning projections (Theorems~\ref{thm:main} and~\ref{thm:BFF} and Section~\ref{sec:proof-main}) we also fix an integer $m$ with $1\le m<d$; $G(d,m)$, $\gamma_{d,m}$ and $P_V$ are as in Section~\ref{sub:background}.

\begin{definition}[Lower dimension]\label{def:dimL}
\[
\dimL E=\sup\Big\{\alpha\ge0:\ \exists\, c,\rho>0\ \text{such that}\
\inf_{x\in E}N_r\big(B(x,R)\cap E\big)\ge c\Big(\frac Rr\Big)^{\alpha}
\ \ \forall\,0<r<R<\rho\Big\}.
\]
\end{definition}

\begin{remark}\label{rem:monotone}
If $\alpha<\dimL E$, there is $\alpha''>\alpha$ in the set whose supremum defines $\dimL E$, and since $R/r>1$ we have
$(R/r)^{\alpha''}\ge(R/r)^{\alpha}$. Hence the inequality in Definition~\ref{def:dimL} holds for $\alpha$ (with suitable $c,\rho$).
Moreover, since $B(x,R)\subset\cb xR$, we have $N_r(\cb xR\cap E)\ge N_r(B(x,R)\cap E)$, so the same inequality holds with closed balls.
\end{remark}

\begin{definition}[Intermediate dimensions, Falconer--Fraser--Kempton]\label{def:dimtheta}
Let $\theta\in(0,1]$ and let $F\subset\R^d$ be bounded. The lower intermediate dimension $\ldimth F$ is the infimum of all $u\ge0$ such that:
for every $\eps>0$ and every $\delta_0>0$ there exist $\delta\in(0,\delta_0]$ and a countable cover $F\subset\bigcup_jU_j$ with
$\delta^{1/\theta}\le|U_j|\le\delta$ and $\sum_j|U_j|^{u}\le\eps$.
The upper intermediate dimension $\udimth F$ is the infimum of all $u\ge0$ such that: for every $\eps>0$ there exists $\delta_0>0$ such that
for every $\delta\in(0,\delta_0]$ there is a cover as above with $\sum_j|U_j|^{u}\le\eps$.
\end{definition}

It is well known that $\dimL E\le\dim_H E\le\ldimth E\le\udimth E\le d$ for every $\theta\in(0,1]$.

\subsection{Dimension profiles and the theorem of Burrell, Falconer and Fraser}\label{sub:known}

\begin{definition}[Kernels, capacities and dimension profiles]\label{def:profiles}
Let $\theta\in(0,1]$, $0<h<1$ and $0\le\sigma\le m$. Define $\varphi^{\sigma,m}_{h,\theta}:\R^d\to[0,1]$ by
\[
\varphi^{\sigma,m}_{h,\theta}(x)=
\begin{cases}
1, & |x|<h,\\[2pt]
\big(h/|x|\big)^{\sigma}, & h\le|x|\le h^{\theta},\\[2pt]
h^{\theta(m-\sigma)+\sigma}\,|x|^{-m}, & |x|>h^{\theta},
\end{cases}
\]
and the capacity
\[
\Capac^{\sigma,m}_{h,\theta}(E)=\Big(\inf_{\mu\in\mathcal M(E)}\iint\varphi^{\sigma,m}_{h,\theta}(x-y)\,d\mu(x)\,d\mu(y)\Big)^{-1}.
\]
The lower and upper $\theta$-intermediate dimension profiles $\ldimm E$ and $\udimm E$ are the unique numbers $\sigma\in[0,m]$ such that, respectively,
\[
\liminf_{h\to0}\frac{\log\Capac^{\sigma,m}_{h,\theta}(E)}{-\log h}=\sigma
\qquad\text{and}\qquad
\limsup_{h\to0}\frac{\log\Capac^{\sigma,m}_{h,\theta}(E)}{-\log h}=\sigma .
\]
\end{definition}

\begin{theorem}[{\cite[Lemma~3.2, Theorem~5.1]{BFF}}]\label{thm:BFF}
Let $\theta\in(0,1]$.
\begin{enumerate}[label=\textup{(\alph*)}]
\item If $\sigma\in[0,m]$ and $\liminf_{h\to0}\log\Capac^{\sigma,m}_{h,\theta}(E)/(-\log h)\ge\sigma$, then $\sigma\le\ldimm E$.
The same holds with $\limsup$ and $\udimm E$.
\item For $\gamma_{d,m}$-almost every $V\in G(d,m)$, $\ \ldimth P_VE=\ldimm E$ and $\udimth P_VE=\udimm E$.
\end{enumerate}
\end{theorem}

\subsection{The two-scale Frostman lemma}\label{sub:lemma}

Theorem~\ref{thm:frostman} is deduced from the following statements, which are formulated in terms of the large scale $\delta$ (the small scale of Theorem~\ref{thm:frostman} is $r=\delta^{1/\theta}$). Lemma~\ref{lem:main} is proved in Section~\ref{sec:proof-frostman} and Proposition~\ref{prop:dimtheta} in Section~\ref{sec:deduction}.

\begin{definition}[Minimal-mass hypothesis]\label{def:H}
Let $\theta\in(0,1]$, $t>0$, $\delta\in(0,1)$ and $\eps>0$. We say that $\Hyp(\theta,t,\delta,\eps)$ holds if
\[
\text{every countable cover } E\subset\bigcup_jU_j\ \text{with}\ \delta^{1/\theta}\le|U_j|\le\delta\ \ \forall j
\quad\text{satisfies}\quad \sum_j|U_j|^{t}>\eps .
\]
\end{definition}

\begin{lemma}[Two-scale Frostman lemma]\label{lem:main}
Let $\theta\in(0,1]$, let $E\subset\R^d$ be compact, let $0\le s\le t$ with $t>0$, and assume that either $s=0$ or $s<\dimL E$. Let $\eps>0$.
There exist constants $c>0$ and $\delta_*\in(0,\tfrac12]$, depending on $d,E,s,t,\eps$ but \emph{not} on $\delta$, such that:
if $\delta\in(0,\delta_*]$ and $\Hyp(\theta,t,\delta,\eps)$ holds, then there is a Borel probability measure $\mu$ with $\spt\mu\subset E$ such that, for every $z\in\R^d$,
\begin{equation}\label{eq:twoscale}
\mu\big(B(z,r)\big)\le
\begin{cases}
c\,\big(\delta^{1/\theta}\big)^{t-s}\,r^{s}, & 0<r<\delta^{1/\theta},\\[2pt]
c\,r^{t}, & \delta^{1/\theta}\le r\le\delta .
\end{cases}
\end{equation}
\end{lemma}

\begin{proposition}[Two-scale Frostman measures, in terms of $\delta$]\label{prop:dimtheta}
Let $\theta\in(0,1]$, let $E\subset\R^d$ be compact, let $0\le s\le t$ with $t>0$, and assume that either $s=0$ or $s<\dimL E$.
\begin{enumerate}[label=(\alph*)]
\item If $t<\ldimth E$, there exist $c>0$ and $\delta_0>0$ such that for \emph{every} $\delta\in(0,\delta_0]$ there is a Borel probability measure
$\mu_\delta$ with $\spt\mu_\delta\subset E$ satisfying \eqref{eq:twoscale}.
\item If $t<\udimth E$, there exists $c>0$ such that for every $\delta_0>0$ there are $\delta\in(0,\delta_0)$ and a Borel probability measure
$\mu_\delta$ with $\spt\mu_\delta\subset E$ satisfying \eqref{eq:twoscale}.
\end{enumerate}
\end{proposition}

% =====================================================================
\section{Proof of Lemma~\ref{lem:main}}\label{sec:proof-frostman}

Throughout this section $\theta$, $E$, $s$, $t$ and $\eps$ are fixed as in Lemma~\ref{lem:main}. The measure is built on a tree of nested nets. Below the scale $\delta^{1/\theta}$ the mass of each node is split equally among its children, and the branching provided by the lower dimension yields the $s$-dimensional decay. Between the scales $\delta^{1/\theta}$ and $\delta$ the mass is truncated from above, as in the classical proof of Frostman's lemma, and the hypothesis $\Hyp(\theta,t,\delta,\eps)$ prevents the truncation from destroying too much mass. After fixing the constants we record two auxiliary facts, on the tree (Lemma~\ref{lem:tree}) and on the truncation (Lemma~\ref{lem:truncation}), and then prove Lemma~\ref{lem:main}.

\paragraph{Constants.}
If $s=0$, put $q:=16$ and $\rho_L:=1$. If $s>0$, then $s<\dimL E$; pick $\alpha$ with $s<\alpha<\dimL E$. By Remark~\ref{rem:monotone} there are $c_L,\rho_L>0$ such that
\begin{equation}\label{eq:cL}
N_r\big(\cb xR\cap E\big)\ge c_L\Big(\frac Rr\Big)^{\alpha}\qquad\forall x\in E,\ \ 0<r<R<\rho_L ,
\end{equation}
and, since $\alpha>s$, we can fix a real number $q\ge16$ such that
\begin{equation}\label{eq:q}
c_L\Big(\frac q8\Big)^{\alpha}\ge q^{s}.
\end{equation}
In both cases put
\[
\delta_*:=\min\{\rho_L,\tfrac12\},\qquad \eps':=\big(\tfrac38\big)^{t}\eps,\qquad c:=\frac{7^d\,q^{\,d+t}}{\eps'} .
\]
These constants depend only on $d,E,s,t,\eps$ (and on the choice of $\alpha$); they do not depend on $\delta$.

\paragraph{Nets and the tree.}
A set $N\subset E$ is \emph{$\rho$-separated} if $|x-y|\ge\rho$ for all distinct $x,y\in N$, and it is a \emph{maximal} $\rho$-separated subset of $E$ if no $\rho$-separated subset of $E$ strictly contains it; equivalently, $\operatorname{dist}(e,N)<\rho$ for every $e\in E$. If $N$ is $\rho$-separated, the balls $B(x,\rho/2)$, $x\in N$, are pairwise disjoint, and those with $x\in B(z,a\rho)$ are contained in $B(z,(a+\frac12)\rho)$; comparing volumes,
\begin{equation}\label{eq:counting}
\#\big(N\cap B(z,a\rho)\big)\le(2a+1)^d\qquad(z\in\R^d,\ a>0).
\end{equation}
Hence the $\rho$-separated subsets of the compact set $E$ are finite, with cardinality bounded in terms of $\rho$, and every $\rho$-separated subset of $E$ is contained in a maximal one.

Let $\rho_0>0$ and put $\rho_i:=q^{-i}\rho_0$ for $i\ge0$. Since $q\ge16$,
\begin{equation}\label{eq:geometric}
\rho_{i+1}=\frac{\rho_i}{q}\le\frac{\rho_i}{16},\qquad \sum_{j\ge i}\rho_j=\frac{q}{q-1}\,\rho_i\le\frac{16}{15}\,\rho_i .
\end{equation}
Let $N_0$ be a maximal $\rho_0$-separated subset of $E$ and, given $N_i$, which is $\rho_{i+1}$-separated because $\rho_{i+1}<\rho_i$, let $N_{i+1}$ be a maximal $\rho_{i+1}$-separated subset of $E$ containing $N_i$. For $y\in N_{i+1}$ let $p_i(y)$ be a point of $N_i$ closest to $y$, chosen with a fixed tie-breaking rule; thus $p_i(y)=y$ if $y\in N_i$, and $|y-p_i(y)|=\operatorname{dist}(y,N_i)<\rho_i$ by the maximality of $N_i$.

\begin{figure}[h]
\centering
\includegraphics{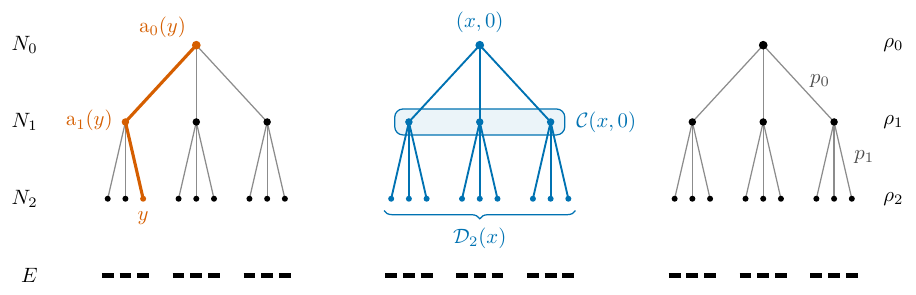}
\caption{A schematic picture of the nets and the tree, for a Cantor set $E$ on a line and $q=4$ (in the proof $q\ge16$). Row $i$ shows the net $N_i$, a maximal $\rho_i$-separated subset of $E$, and each node is placed at the point of $E$ it represents. Each node $(y,i+1)$ is joined to its parent $(p_i(y),i)$; vertical edges join the copies of the same point at consecutive levels, so that $x\in\Ch(x,i)$. In blue: a node $(x,0)$, its children $\Ch(x,0)$ and its level-$2$ descendants $\Desc_2(x)$. In orange: a point $y\in N_2$ and its ancestors $\anc_1(y)$ and $\anc_0(y)$.}
\label{fig:tree}
\end{figure}

The \emph{nodes} are the pairs $(x,i)$ with $i\ge0$ and $x\in N_i$; the same point may appear at several levels, and we write $x\in N_i$ when the level is clear. The \emph{parent} of $(y,i+1)$ is $(p_i(y),i)$, and the set of \emph{children} of $(x,i)$ is $\Ch(x,i):=\{y\in N_{i+1}:p_i(y)=x\}$; note that $x\in\Ch(x,i)$. For $y\in N_n$ and $0\le i\le n$ let $\anc_i(y):=p_i\circ p_{i+1}\circ\cdots\circ p_{n-1}(y)$, with $\anc_n(y)=y$; since $p_j(y)=y$ for $y\in N_j$, this does not depend on the level $n$ at which $y$ is considered. For $x\in N_i$ and $n\ge i$ let $\Desc_n(x):=\{y\in N_n:\anc_i(y)=x\}$ be the set of level-$n$ descendants of the node $(x,i)$. For fixed $n\ge i$ the sets $\Desc_n(x)$, $x\in N_i$, form a partition of $N_n$, and for $n>i$ the set $\Desc_n(x)$ is the disjoint union of the sets $\Desc_n(y)$, $y\in\Ch(x,i)$. See Figure~\ref{fig:tree}.

\begin{lemma}[The tree]\label{lem:tree}
Let $\rho_0>0$ and let $N_i$, $p_i$ be as above.
\begin{enumerate}[label=\textup{(\alph*)}]
\item If $0\le i\le n$ and $y\in N_n$, then $|y-\anc_i(y)|\le\sum_{j=i}^{n-1}\rho_j\le\frac{16}{15}\rho_i$.
\item If $\rho_0<\rho_L$, then $\#\Ch(x,i)\ge q^{s}$ for every $i\ge0$ and every $x\in N_i$.
\end{enumerate}
\end{lemma}

\begin{proof}
(a) Put $y_n:=y$ and $y_j:=p_j(y_{j+1})$ for $j=n-1,\dots,i$, so that $y_i=\anc_i(y)$. Since $|y_{j+1}-y_j|<\rho_j$, the claim follows from the triangle inequality and~\eqref{eq:geometric}.

(b) If $s=0$ there is nothing to prove, because $x\in\Ch(x,i)$. Let $s>0$, $i\ge0$ and $x\in N_i$. First, if $y\in N_{i+1}$ and $|y-x|<\rho_i/2$, then for every $z\in N_i\setminus\{x\}$
\[
|y-z|\ge|z-x|-|y-x|>\rho_i-\tfrac{\rho_i}{2}>|y-x|,
\]
so $x$ is the unique point of $N_i$ closest to $y$, and $y\in\Ch(x,i)$. Second, if $e\in E\cap\cb x{\rho_i/4}$, the maximality of $N_{i+1}$ gives $y\in N_{i+1}$ with $|e-y|<\rho_{i+1}$, and then $|y-x|<\rho_i/4+\rho_i/16<\rho_i/2$ by~\eqref{eq:geometric}. Therefore the balls $B(y,\rho_{i+1})$, $y\in\Ch(x,i)$, which have diameter at most $2\rho_{i+1}$, cover $E\cap\cb x{\rho_i/4}$. Since $x\in E$ and $0<2\rho_{i+1}=2\rho_i/q<\rho_i/4<\rho_L$ (because $q>8$ and $\rho_i\le\rho_0<\rho_L$), \eqref{eq:cL} and~\eqref{eq:q} give
\[
\#\Ch(x,i)\ \ge\ N_{2\rho_{i+1}}\big(E\cap\cb x{\rho_i/4}\big)\ \ge\ c_L\Big(\frac{\rho_i/4}{2\rho_i/q}\Big)^{\alpha}=c_L\Big(\frac q8\Big)^{\alpha}\ \ge\ q^{s}. \qedhere
\]
\end{proof}

The second auxiliary fact is the truncation step of the classical proof of Frostman's lemma. It only involves the levels $0,\dots,\ell$ of the tree; we include the proof for completeness.

\begin{lemma}[Truncation]\label{lem:truncation}
Let $\rho_0>0$ and let $N_i$, $p_i$ be as above. Let $\ell\ge0$ and $b_0,\dots,b_\ell>0$. There is a function $\kappa:N_\ell\to(0,1]$ such that the numbers
\[
W_j(x):=b_\ell\sum_{y\in\Desc_\ell(x)}\kappa(y)\qquad(0\le j\le\ell,\ x\in N_j)
\]
satisfy:
\begin{enumerate}[label=\textup{(\roman*)}]
\item $W_j(x)\le b_j$ for all $0\le j\le\ell$ and $x\in N_j$;
\item for every $y\in N_\ell$ there is $j\in\{0,\dots,\ell\}$ such that $W_j(\anc_j(y))=b_j$.
\end{enumerate}
\end{lemma}

\begin{proof}
We define functions $\kappa^{(i)}:N_\ell\to(0,1]$ for $i=\ell,\ell-1,\dots,0$, and put $\kappa:=\kappa^{(0)}$. For each $i$ write
\[
W^{(i)}_j(x):=b_\ell\sum_{y\in\Desc_\ell(x)}\kappa^{(i)}(y)\qquad(0\le j\le\ell,\ x\in N_j),
\]
which is positive because $x\in\Desc_\ell(x)$. Let $\kappa^{(\ell)}\equiv1$ and, for $i=\ell-1,\dots,0$,
\[
\kappa^{(i)}(y):=\min\Big\{1,\ \frac{b_i}{W^{(i+1)}_i(\anc_i(y))}\Big\}\,\kappa^{(i+1)}(y)\qquad(y\in N_\ell).
\]
In words: if the total weight below a node $x\in N_i$ exceeds $b_i$, all the weights below $x$ are multiplied by a common factor, so that the total becomes $b_i$; otherwise nothing below $x$ changes. If $x\in N_j$ with $j\ge i$, all $y\in\Desc_\ell(x)$ have the same ancestor $\anc_i(y)=\anc_i(x)$, hence
\begin{equation}\label{eq:stage}
W^{(i)}_j(x)=\min\Big\{1,\ \frac{b_i}{W^{(i+1)}_i(\anc_i(x))}\Big\}\,W^{(i+1)}_j(x)\qquad(0\le i<\ell,\ i\le j\le\ell,\ x\in N_j).
\end{equation}
In particular $W^{(i)}_i(x)=\min\{W^{(i+1)}_i(x),\,b_i\}$. Moreover $W^{(i)}_j\le W^{(i+1)}_j$ for all $j$, since $\kappa^{(i)}\le\kappa^{(i+1)}$, and $W_j=W^{(0)}_j$.

(i) If $j=\ell$, then $W_\ell(x)\le W^{(\ell)}_\ell(x)=b_\ell$. If $j<\ell$, then $W_j(x)\le W^{(j)}_j(x)=\min\{W^{(j+1)}_j(x),b_j\}\le b_j$.

(ii) We prove by downward induction on $i=\ell,\dots,0$ the statement

$(S_i)$: \emph{for every $y\in N_\ell$ there is $j\in\{i,\dots,\ell\}$ such that $W^{(i)}_j(\anc_j(y))=b_j$.}

$(S_\ell)$ holds because $W^{(\ell)}_\ell(y)=b_\ell$. Assume $(S_{i+1})$, let $y\in N_\ell$, and let $j\in\{i+1,\dots,\ell\}$ be such that $z:=\anc_j(y)$ satisfies $W^{(i+1)}_j(z)=b_j$. Put $x:=\anc_i(y)=\anc_i(z)$. If $W^{(i+1)}_i(x)\ge b_i$, then $W^{(i)}_i(x)=b_i$. Otherwise the factor in~\eqref{eq:stage} equals $1$, and $W^{(i)}_j(z)=W^{(i+1)}_j(z)=b_j$. In both cases $(S_i)$ holds, and $(S_0)$ is~(ii).
\end{proof}

\begin{proof}[Proof of Lemma~\ref{lem:main}]
Let $\delta\in(0,\delta_*]$ be such that $\Hyp(\theta,t,\delta,\eps)$ holds, and write $\lambda:=\delta^{1/\theta}$; since $\delta<1$ and $1/\theta\ge1$, we have $\lambda\le\delta$.

\emph{Step 1: scales.} Let $\ell\ge0$ be the largest integer with $\lambda q^{\ell}\le\delta$ (it exists because $\lambda\le\delta$ and $q>1$), and apply the construction above with $\rho_0:=\frac38\lambda q^{\ell}$. Then $\rho_\ell=\frac38\lambda$, and, by the choice of $\ell$ and since $\delta\le\delta_*\le\rho_L$,
\begin{equation}\label{eq:scales}
\tfrac83\rho_\ell=\lambda,\qquad \tfrac83\rho_0\le\delta<\tfrac83\,q\,\rho_0,\qquad \rho_0\le\tfrac38\delta<\rho_L .
\end{equation}
In particular, Lemma~\ref{lem:tree}(b) gives $\#\Ch(x,i)\ge q^s$ for every node $(x,i)$.

\emph{Step 2: weights.} Below the level $\ell$ we split the mass equally among children: let $\omega_\ell(y):=\rho_\ell^{\,t}$ for $y\in N_\ell$, and
\[
\omega_{n+1}(y):=\frac{\omega_n(p_n(y))}{\#\Ch(p_n(y),n)}\qquad(n\ge\ell,\ y\in N_{n+1}).
\]
Then $\omega_n(x)=\sum_{y\in\Ch(x,n)}\omega_{n+1}(y)$ for $n\ge\ell$ and $x\in N_n$, and, by Step~1, $\omega_n\le q^{-s(n-\ell)}\rho_\ell^{\,t}=\rho_\ell^{\,t-s}\rho_n^{\,s}$ on $N_n$. Above the level $\ell$ we truncate: let $\kappa$ and $W_j$ be given by Lemma~\ref{lem:truncation} with $b_j:=\rho_j^{\,t}$, $0\le j\le\ell$, and define
\[
w_n(y):=\kappa\big(\anc_\ell(y)\big)\,\omega_n(y)\quad(n\ge\ell,\ y\in N_n),\qquad w_j(x):=W_j(x)\quad(0\le j\le\ell,\ x\in N_j).
\]
The two definitions agree for $n=j=\ell$, because $\omega_\ell\equiv\rho_\ell^{\,t}=b_\ell$. These weights have the following properties.
\begin{enumerate}[label=\textup{(W\arabic*)}]
\item $w_i(x)=\sum_{y\in\Ch(x,i)}w_{i+1}(y)$ for every node $(x,i)$; consequently $w_i(x)=\sum_{y\in\Desc_n(x)}w_n(y)$ for all $n\ge i$.
\item $w_j(x)\le\rho_j^{\,t}$ for $0\le j\le\ell$ and $x\in N_j$.
\item $w_n(x)\le\rho_\ell^{\,t-s}\rho_n^{\,s}$ for $n\ge\ell$ and $x\in N_n$.
\item For every $y\in N_\ell$ there is $j\in\{0,\dots,\ell\}$ such that $w_j(\anc_j(y))=\rho_j^{\,t}$.
\end{enumerate}
For $i\ge\ell$, (W1) follows from the corresponding identity for $\omega$, because a node and its children have the same ancestor at level $\ell$; for $i<\ell$ it follows from the definition of $W_i$, because $\Desc_\ell(x)$ is the disjoint union of the sets $\Desc_\ell(y)$, $y\in\Ch(x,i)$. The second assertion of (W1) follows by induction on $n$. (W2) and (W4) are Lemma~\ref{lem:truncation}(i) and~(ii), and (W3) follows from $\kappa\le1$ and the bound for $\omega_n$.

\emph{Step 3: the total mass.} Let $M:=\sum_{y\in N_\ell}w_\ell(y)$. Call a node $(x,j)$ with $0\le j\le\ell$ \emph{saturated} if $w_j(x)=\rho_j^{\,t}$, and let $\mathcal S$ be the set of saturated nodes $(x,j)$ such that $(\anc_{j'}(x),j')$ is not saturated for any $j'<j$. By (W4), every $y\in N_\ell$ lies in $\Desc_\ell(x)$ for some $(x,j)\in\mathcal S$: take the saturated node $(\anc_j(y),j)$ with the smallest $j$. This node is unique: if $(x,j),(x',j')\in\mathcal S$, $j\le j'$, both have $y$ as a descendant, then $x=\anc_j(x')$, and the definition of $\mathcal S$ forces $j=j'$ and $x=x'$. Hence the sets $\Desc_\ell(x)$, $(x,j)\in\mathcal S$, form a partition of $N_\ell$, and by (W1)
\[
M=\sum_{(x,j)\in\mathcal S}\ \sum_{y\in\Desc_\ell(x)}w_\ell(y)=\sum_{(x,j)\in\mathcal S}w_j(x)=\sum_{(x,j)\in\mathcal S}\rho_j^{\,t}.
\]
For $(x,j)\in\mathcal S$ let $U_{x,j}:=\cb x{\frac43\rho_j}$. These sets cover $E$: if $e\in E$, the maximality of $N_\ell$ gives $y\in N_\ell$ with $|e-y|<\rho_\ell$, and if $(x,j)\in\mathcal S$ is the node with $y\in\Desc_\ell(x)$, then Lemma~\ref{lem:tree}(a) and~\eqref{eq:geometric} give
\[
|e-x|<\rho_\ell+\sum_{i=j}^{\ell-1}\rho_i=\sum_{i=j}^{\ell}\rho_i\le\tfrac{16}{15}\rho_j<\tfrac43\rho_j .
\]
Moreover, by~\eqref{eq:scales}, $\lambda=\frac83\rho_\ell\le|U_{x,j}|=\frac83\rho_j\le\frac83\rho_0\le\delta$. Thus $\{U_{x,j}\}_{(x,j)\in\mathcal S}$ is a finite cover of $E$ admissible in $\Hyp(\theta,t,\delta,\eps)$, and
\[
\eps<\sum_{(x,j)\in\mathcal S}|U_{x,j}|^{t}=\big(\tfrac83\big)^{t}\sum_{(x,j)\in\mathcal S}\rho_j^{\,t}=\big(\tfrac83\big)^{t}M,
\qquad\text{that is,}\qquad M>\eps'.
\]

\emph{Step 4: the measure and its ball estimates.} For $n\ge\ell$ let $\mu_n:=\sum_{y\in N_n}w_n(y)\,\eta_y$, where $\eta_y$ is the Dirac mass at $y$. By (W1), $\mu_n(\R^d)=\sum_{x\in N_\ell}w_\ell(x)=M$, and $\spt\mu_n\subset N_n\subset E$. Since $E$ is compact, a subsequence $(\mu_{n_k})$ converges weakly to a Borel measure $\nu$ with $\nu(\R^d)=M$ and $\spt\nu\subset E$.

Let $z\in\R^d$, $r>0$ and $i\ge0$. If $n\ge\max\{i,\ell\}$ and $y\in N_n\cap B(z,r)$, then $x:=\anc_i(y)$ satisfies $|x-z|<r+\frac{16}{15}\rho_i$ by Lemma~\ref{lem:tree}(a). Grouping the points of $N_n\cap B(z,r)$ according to their ancestor at level $i$ and using (W1), we see that $\mu_n(B(z,r))$ is at most the sum of $w_i(x)$ over the $x\in N_i$ with $|x-z|<r+\frac{16}{15}\rho_i$. As $B(z,r)$ is open, $\nu(B(z,r))\le\liminf_k\mu_{n_k}(B(z,r))$, and hence
\begin{equation}\label{eq:nodes}
\nu\big(B(z,r)\big)\le\sum_{\substack{x\in N_i\\ |x-z|<r+\frac{16}{15}\rho_i}}w_i(x)\qquad(z\in\R^d,\ r>0,\ i\ge0).
\end{equation}
We now show that, for every $z\in\R^d$,
\begin{equation}\label{eq:nu}
\nu\big(B(z,r)\big)\le
\begin{cases}
7^d q^{s}\,\rho_\ell^{\,t-s}\,r^{s}, & 0<r<\rho_\ell,\\[2pt]
7^d q^{\,d+t}\,r^{t}, & \rho_\ell\le r\le\delta .
\end{cases}
\end{equation}
Let first $0<r\le\rho_0$, and let $i\ge0$ be such that $\rho_{i+1}<r\le\rho_i$. The nodes in~\eqref{eq:nodes} satisfy $|x-z|<\rho_i+\frac{16}{15}\rho_i<3\rho_i$, so there are at most $7^d$ of them by~\eqref{eq:counting}; moreover $\rho_i=q\rho_{i+1}<qr$. If $r<\rho_\ell$, then $i\ge\ell$ (because $\rho_{i+1}<\rho_\ell$), and (W3) gives $w_i(x)\le\rho_\ell^{\,t-s}\rho_i^{\,s}\le q^s\rho_\ell^{\,t-s}r^s$; this is the first case of~\eqref{eq:nu}. If $\rho_\ell\le r\le\rho_0$, then $i\le\ell$ (because $\rho_i\ge\rho_\ell$), and (W2) gives $w_i(x)\le\rho_i^{\,t}\le q^tr^t$, so that $\nu(B(z,r))\le7^dq^tr^t$. Finally, let $\rho_0<r\le\delta$ and take $i=0$ in~\eqref{eq:nodes}. By~\eqref{eq:scales} and $q\ge16$,
\[
|x-z|<r+\tfrac{16}{15}\rho_0<\tfrac83q\rho_0+\tfrac{q}{15}\rho_0<3q\rho_0,
\]
so by~\eqref{eq:counting} there are at most $(6q+1)^d\le(7q)^d$ such nodes, and $w_0(x)\le\rho_0^{\,t}<r^t$ by (W2). Hence $\nu(B(z,r))\le7^dq^dr^t$, which completes the proof of~\eqref{eq:nu}.

\emph{Step 5: conclusion.} Let $\mu:=\nu/M$. Then $\mu$ is a Borel probability measure with $\spt\mu\subset E$, and $\mu\le\nu/\eps'$ by Step~3. Since $s\le t$, the constants in~\eqref{eq:nu} are at most $7^dq^{d+t}=c\,\eps'$. Recall that $\rho_\ell<\lambda$. If $0<r<\rho_\ell$, then $\mu(B(z,r))\le c\,\rho_\ell^{\,t-s}r^s\le c\,\lambda^{t-s}r^s$. If $\rho_\ell\le r<\lambda$, then $\mu(B(z,r))\le c\,r^{t-s}r^s\le c\,\lambda^{t-s}r^s$. If $\lambda\le r\le\delta$, then $\mu(B(z,r))\le c\,r^t$. This is~\eqref{eq:twoscale}.
\end{proof}

% =====================================================================
\section{Proof of Proposition~\ref{prop:dimtheta} and Theorem~\ref{thm:frostman}}\label{sec:deduction}

We first prove Proposition~\ref{prop:dimtheta}; the proof of Theorem~\ref{thm:frostman} follows.

\begin{proof}[Proof of Proposition~\ref{prop:dimtheta}(a)]
Let $t<\ldimth E$. Then $t$ is not in the set whose infimum defines $\ldimth E$. Negating the property in Definition~\ref{def:dimtheta}: there exist $\eps>0$ and $\delta_0'>0$ such that
for every $\delta\in(0,\delta_0']$ \emph{every} cover of $E$ with $\delta^{1/\theta}\le|U_j|\le\delta$ satisfies $\sum_j|U_j|^t>\eps$; that is, $\Hyp(\theta,t,\delta,\eps)$ holds for all $\delta\le\delta_0'$.
Let $c$ and $\delta_*$ be the constants of Lemma~\ref{lem:main} for these $\eps$ and $t$, and set $\delta_0:=\min\{\delta_0',\delta_*\}$. For each $\delta\in(0,\delta_0]$ the lemma yields a measure $\mu_\delta$ satisfying \eqref{eq:twoscale}.
\end{proof}

\begin{proof}[Proof of Proposition~\ref{prop:dimtheta}(b)]
Let $t<\udimth E$. Negating now the property defining $\udimth$: there exists $\eps>0$ such that for every $\delta_0>0$ there is $\delta\in(0,\delta_0]$ for which every cover of $E$ with $\delta^{1/\theta}\le|U_j|\le\delta$ satisfies $\sum_j|U_j|^t>\eps$.
That is, $\Hyp(\theta,t,\delta,\eps)$ holds for arbitrarily small $\delta$. Since $\eps$ is fixed, so are the constants $c$ and $\delta_*$ of Lemma~\ref{lem:main}.
Given $\delta_0>0$, apply this property with $\min\{\delta_0,\delta_*\}/2$ in place of $\delta_0$ to get $\delta<\delta_0$ with $\delta\le\delta_*$ and $\Hyp(\theta,t,\delta,\eps)$; the lemma then produces $\mu_\delta$.
\end{proof}

\begin{proof}[Proof of Theorem~\ref{thm:frostman}]
Since $0\le s<t$, Proposition~\ref{prop:dimtheta} applies. For $r\in(0,1)$ put $\delta:=r^{\theta}\in(0,1)$, so that $\delta^{1/\theta}=r$. Writing $u$ for the radius of the ball, \eqref{eq:twoscale} for this $\delta$ says precisely that $\mu\in\mathcal M(E)$ satisfies \eqref{eq:A1}--\eqref{eq:A2} with this $r$.

(a) Let $t<\ldimth E$. Proposition~\ref{prop:dimtheta}(a) gives $c>0$ and $\delta_0>0$; decreasing $\delta_0$ preserves the conclusion, so we may assume $\delta_0<1$. Put $r_0:=\delta_0^{1/\theta}\in(0,1)$. For every $r\in(0,r_0]$ we have $\delta=r^\theta\in(0,\delta_0]$, and the measure $\mu_\delta$ given by the proposition is the required $\mu_r$.

(b) Let $t<\udimth E$. Proposition~\ref{prop:dimtheta}(b) gives $c>0$. Given $r_0\in(0,1)$, apply it with $\delta_0:=r_0^\theta$: there are $\delta\in(0,\delta_0)$ and $\mu_\delta$ satisfying \eqref{eq:twoscale}. Then $r:=\delta^{1/\theta}\in(0,r_0)$, $\delta=r^\theta$, and $\mu_r:=\mu_\delta$ is as required.
\end{proof}

For $s=0$, condition~\eqref{eq:A1} follows from~\eqref{eq:A2} with $u=r$, so in this case Theorem~\ref{thm:frostman} reduces to the Frostman-type lemma for intermediate dimensions~\cite{FFK,Ba}; the argument above gives a self-contained proof of it.

% =====================================================================
\section{Proof of Theorem~\ref{thm:main}}\label{sec:proof-main}

\subsection{The function $\Bd$}

\begin{lemma}\label{lem:B}
Let $0\le s<t\le d$ with $s<m$. Put
\[
D:=1+\Big(\frac1m-\frac1d\Big)t-\frac sm,\qquad \beta:=\frac{t-s+m(1-t/d)}{m-s}.
\]
Then:
\begin{enumerate}[label=\textup{(\roman*)}]
\item $mD=t-s+m(1-t/d)>0$, and
\[
\Bd(t,s)=s+\frac{(t-s)(m-s)}{t-s+m(1-t/d)}\ >\ s .
\]
\item $\Bd(t,s)\le\min\{t,m\}$.
\item $\beta\ge1$, $\ (t-s)/\beta=\Bd(t,s)-s$, and $\ \beta\big(m-\Bd(t,s)\big)=m(1-t/d)$.
\end{enumerate}
Moreover, $\Bd$ is continuous on $\{(t,s):0\le s\le t\le d,\ s<m\}$ and $\Bd(t,s)\ge s$ there (with equality when $s=t$).
\end{lemma}
\begin{proof}
(i) $mD=m+t-mt/d-s=t-s+m(1-t/d)$, which is positive because $t>s$ and $t\le d$. Next,
\[
t\Big(1-\frac sd\Big)-sD=t-\frac{st}d-s-\frac{st}{m}+\frac{st}{d}+\frac{s^2}{m}=(t-s)\Big(1-\frac sm\Big)=\frac{(t-s)(m-s)}m ,
\]
hence $\Bd(t,s)-s=\dfrac{(t-s)(m-s)/m}{D}=\dfrac{(t-s)(m-s)}{t-s+m(1-t/d)}>0$.

(ii) Since $t>s$, $\Bd(t,s)\le t$ is equivalent to $m-s\le t-s+m(1-t/d)$, i.e.\ $mt/d\le t$, which holds because $m\le d$.
And $\Bd(t,s)\le m$ is equivalent to $(t-s)(m-s)\le(m-s)\big(t-s+m(1-t/d)\big)$, true because $m(1-t/d)\ge0$.

(iii) $\beta\ge1$ is equivalent to $t-s+m-mt/d\ge m-s$, i.e.\ $t(1-m/d)\ge0$. By (i), $(t-s)/\beta=(t-s)(m-s)/(t-s+m(1-t/d))=\Bd(t,s)-s$. Finally,
\[
\beta\big(m-\Bd(t,s)\big)=\beta(m-s)-\beta\big(\Bd(t,s)-s\big)=\big(t-s+m(1-t/d)\big)-(t-s)=m(1-t/d).
\]

For the last assertion: when $s\le t$ we have $D\ge1+(1/m-1/d)s-s/m=1-s/d>0$, so $\Bd$ is a rational function with positive denominator, hence continuous; $\Bd(t,s)\ge s$ follows from (i) for $s<t$, and for $s=t$ a direct computation gives $\Bd(t,t)=t(1-t/d)/(1-t/d)=t$.
\end{proof}

\subsection{The kernel estimate}

\begin{proposition}\label{prop:kernel}
Let $\theta\in(0,1]$, $0\le s<t\le d$ with $s<m$, let $c>0$ and $\sigma\in\big(s,\Bd(t,s)\big)$. Let $\beta=\beta(t,s)$ be as in Lemma~\ref{lem:B}. Then there is a constant $C$, depending only on $d,m,\theta,s,t,\sigma,c$, such that the following holds.
Let $r\in(0,1)$, $h:=r^{\beta}$, and let $\mu$ be a Borel probability measure on $\R^d$ such that \eqref{eq:A1} and \eqref{eq:A2} hold for all $z\in\R^d$. Then
\[
\int\varphi^{\sigma,m}_{h,\theta}(x-y)\,d\mu(y)\ \le\ C\,h^{\sigma}\qquad\text{for every }x\in\R^d,
\]
and consequently $\displaystyle\iint\varphi^{\sigma,m}_{h,\theta}(x-y)\,d\mu(x)\,d\mu(y)\le C\,h^{\sigma}$.
\end{proposition}

\begin{proof}
Write $\varphi=\varphi^{\sigma,m}_{h,\theta}$ and $\delta:=r^{\theta}$. By Lemma~\ref{lem:B}(ii), $\sigma<\Bd(t,s)\le\min\{t,m\}$, so $s<\sigma<\min\{t,m\}$. Since $\beta\ge1$ and $r<1$ we have
\[
h\le r<1,\qquad h^\theta\le r^\theta=\delta,\qquad r\le\delta .
\]
Also, by Lemma~\ref{lem:B}(iii),
\begin{equation}\label{eq:identities}
r^{t-s}=h^{(t-s)/\beta}=h^{\Bd(t,s)-s},\qquad \beta\big(m-\Bd(t,s)\big)=m(1-t/d).
\end{equation}

 We claim that for all $z\in\R^d$ and $u\ge\delta$,
\begin{equation}\label{eq:A3}
\mu\big(B(z,u)\big)\le\min\{1,\ A\,u^d\},\qquad A:=3^dc\,r^{\theta(t-d)}.
\end{equation}
Indeed, let $W$ be a maximal $\delta$-separated subset of $B(z,u)$. The balls $B(w,\delta)$, $w\in W$, cover $B(z,u)$, and the balls $B(w,\delta/2)$ are pairwise disjoint and contained in $B(z,u+\delta/2)$, so
$\#W\le(2u/\delta+1)^d\le(3u/\delta)^d$. By \eqref{eq:A2} with $u=\delta=r^\theta$, each $\mu(B(w,\delta))\le c\delta^t$. Hence $\mu(B(z,u))\le c(3u/\delta)^d\delta^t=3^dc\,u^d r^{\theta(t-d)}$.

Now, note that the function $\rho\mapsto\varphi(\rho):=\varphi(x)$, $|x|=\rho$, is continuous (at $\rho=h$ both expressions equal $1$; at $\rho=h^\theta$ both equal $h^{\sigma(1-\theta)}$), nonincreasing, piecewise $C^1$, and tends to $0$. Hence $\varphi(\rho)=\int_\rho^\infty\psi$, where $\psi=-\varphi'\ge0$ is given by
\[
\psi(\rho)=0\ (\rho<h),\qquad
\psi(\rho)=\sigma h^{\sigma}\rho^{-\sigma-1}\ (h<\rho<h^\theta),\qquad
\psi(\rho)=m\,h^{\theta(m-\sigma)+\sigma}\rho^{-m-1}\ (\rho>h^\theta).
\]
(If $\theta=1$ the middle range is empty.) By Tonelli's theorem, for every $x\in\R^d$,
\[
\int\varphi(x-y)\,d\mu(y)=\int_0^\infty\psi(\rho)\,\mu\big(B(x,\rho)\big)\,d\rho=J_1+J_2,
\]
where, writing $F(\rho)=\mu(B(x,\rho))$ and $P:=h^{\theta(m-\sigma)+\sigma}$,
\[
J_1=\sigma h^{\sigma}\int_h^{h^\theta}\rho^{-\sigma-1}F(\rho)\,d\rho,\qquad
J_2=m\,P\int_{h^\theta}^{\infty}\rho^{-m-1}F(\rho)\,d\rho .
\]
We shall show $J_1,J_2\le C\,h^\sigma$.

For $\rho\in[h,h^\theta]$ we have $\rho\le h^\theta\le\delta$, so:
for $\rho<r$, \eqref{eq:A1} gives $F(\rho)\le c\,r^{t-s}\rho^s$; for $\rho\ge r$, \eqref{eq:A2} gives $F(\rho)\le c\rho^t$. Therefore, using $\sigma>s$, $\sigma<t$ and \eqref{eq:identities},
\begin{align*}
J_1&\le\sigma c\,r^{t-s}h^\sigma\int_h^\infty\rho^{s-\sigma-1}d\rho+\sigma c\,h^\sigma\int_0^{h^\theta}\rho^{t-\sigma-1}d\rho\\
&=\frac{\sigma c}{\sigma-s}\,r^{t-s}h^{s}+\frac{\sigma c}{t-\sigma}\,h^{\sigma}(h^{\theta})^{t-\sigma}
\ \le\ \Big(\frac{\sigma c}{\sigma-s}+\frac{\sigma c}{t-\sigma}\Big)h^\sigma ,
\end{align*}
because $r^{t-s}h^s=h^{\Bd(t,s)}\le h^\sigma$ (as $h<1$ and $\Bd(t,s)>\sigma$).

For $\rho\in[h^\theta,\infty)$, let $L:=\max\{h^\theta,r\}\le\delta$. Split $[h^\theta,\infty)=[h^\theta,L)\cup[L,\delta)\cup[\delta,\infty)$ and call $J_2^{(1)},J_2^{(2)},J_2^{(3)}$ the corresponding parts of $J_2$.

First consider the range $[h^\theta,L)$. It is nonempty only if $h^\theta<r$, and then $\rho<r$, so $F(\rho)\le c\,r^{t-s}\rho^s$. Since $s<m$,
\[
J_2^{(1)}\le mc\,r^{t-s}P\int_{h^\theta}^{\infty}\rho^{s-m-1}d\rho=\frac{mc}{m-s}\,r^{t-s}\,P\,(h^\theta)^{s-m}
=\frac{mc}{m-s}\,r^{t-s}\,h^{\sigma(1-\theta)+\theta s}.
\]
Since $\sigma(1-\theta)+\theta s-s=(1-\theta)(\sigma-s)\ge 0$ and $h<1$, we
get $h^{\sigma(1-\theta)+\theta s}\le h^{s}$, hence
\[
J_2^{(1)}\le \frac{mc}{m-s}\,r^{t-s}h^{s}\le \frac{mc}{m-s}\,h^{\sigma},
\]
since $r^{t-s}h^{s}=h^{\mathcal{B}(t,s)}\le h^{\sigma}$, as in the estimate of
$J_1$.

Now consider the range $[L,\delta)$. Here $r\le\rho\le r^\theta$, so $F(\rho)\le c\rho^t$ by \eqref{eq:A2}, and $J_2^{(2)}\le mcP\int_L^\delta\rho^{t-m-1}d\rho$.
\begin{itemize}[leftmargin=*]
\item \emph{$t>m$:} $\int_L^\delta\rho^{t-m-1}d\rho\le\delta^{t-m}/(t-m)\le1/(t-m)$ and $P\le h^\sigma$ (because $\theta(m-\sigma)>0$), so $J_2^{(2)}\le\frac{mc}{t-m}h^\sigma$.
\item \emph{$t<m$:} $J_2^{(2)}\le\frac{mc}{m-t}\,P\,L^{t-m}$. If $L=h^\theta$, then $P\,L^{t-m}=h^{\sigma+\theta(t-\sigma)}\le h^\sigma$. If $L=r>h^\theta$, then $h^\theta<r$ means $\beta\theta>1$, so $h^{\theta(m-\sigma)}=r^{\beta\theta(m-\sigma)}\le r^{m-\sigma}\le r^{m-t}$ (using $\sigma<t$, $r<1$), and therefore $P\,r^{t-m}=h^\sigma h^{\theta(m-\sigma)}r^{t-m}\le h^\sigma$.
\item \emph{$t=m$:} $\int_L^\delta\rho^{-1}d\rho=\log(\delta/L)\le\log(1/r)$, and $P=h^\sigma h^{\theta(m-\sigma)}=h^\sigma r^{\kappa}$ with $\kappa=\beta\theta(m-\sigma)>0$. Since $\sup_{0<r<1}r^\kappa\log(1/r)<\infty$, we get $J_2^{(2)}\le C_\kappa\,mc\,h^\sigma$.
\end{itemize}

Finally consider the range $[\delta,\infty)$. By \eqref{eq:A3}, with $u_*:=A^{-1/d}$,
\[
\int_\delta^\infty\rho^{-m-1}\min\{1,A\rho^d\}d\rho\le\int_0^{u_*}A\rho^{d-m-1}d\rho+\int_{u_*}^\infty\rho^{-m-1}d\rho=A^{m/d}\Big(\frac1{d-m}+\frac1m\Big).
\]
Now $A^{m/d}=(3^dc)^{m/d}\,r^{-\theta m(1-t/d)}$, and by \eqref{eq:identities}, $m(1-t/d)=\beta(m-\Bd(t,s))$. Hence
\[
P\,A^{m/d}=(3^dc)^{m/d}\,h^\sigma\,h^{\theta(m-\sigma)}\,r^{-\theta\beta(m-\Bd(t,s))}
=(3^dc)^{m/d}\,h^\sigma\,r^{\theta\beta\,(\Bd(t,s)-\sigma)}\le(3^dc)^{m/d}\,h^\sigma ,
\]
where we used $h^{\theta(m-\sigma)}=r^{\theta\beta(m-\sigma)}$ and $\Bd(t,s)>\sigma$. Thus $J_2^{(3)}\le m(3^dc)^{m/d}\big(\frac1{d-m}+\frac1m\big)h^\sigma$.

In conclusion we have $\int\varphi(x-y)\,d\mu(y)\le C\,h^\sigma$ for every $x$, with $C$ depending only on $d,m,\theta,s,t,\sigma,c$. Integrating in $d\mu(x)$ gives the last assertion.
\end{proof}

\subsection{Proof of the theorem}

\begin{proposition}\label{prop:pairs}
Let $\theta\in(0,1]$, $E\subset\R^d$ compact, and let $0\le s<t$ with $s<m$ and either $s=0$ or $s<\dimL E$.
\begin{enumerate}[label=\textup{(\alph*)}]
\item If $t<\udimth E$, then $\udimm E\ge\Bd(t,s)$.
\item If $t<\ldimth E$, then $\ldimm E\ge\Bd(t,s)$.
\end{enumerate}
\end{proposition}
\begin{proof}
Note $t<\udimth E\le d$. Fix $\sigma\in(s,\Bd(t,s))$ and let $\beta=\beta(t,s)$.

(a) By Theorem~\ref{thm:frostman}(b) there are $c>0$ and sequences $r_k\downarrow0$, $\mu_k\in\mathcal M(E)$, satisfying \eqref{eq:A1}--\eqref{eq:A2} with $r=r_k$. Put $h_k=r_k^\beta\to0$. By Proposition~\ref{prop:kernel},
$\iint\varphi^{\sigma,m}_{h_k,\theta}\,d\mu_k\,d\mu_k\le C\,h_k^\sigma$. Since $\mu_k\in\mathcal M(E)$, the definition of the capacity gives $\Capac^{\sigma,m}_{h_k,\theta}(E)\ge h_k^{-\sigma}/C$, i.e.
\[
\frac{\log\Capac^{\sigma,m}_{h_k,\theta}(E)}{-\log h_k}\ \ge\ \sigma-\frac{\log C}{-\log h_k}\ \longrightarrow\ \sigma .
\]
Hence $\limsup_{h\to0}\log\Capac^{\sigma,m}_{h,\theta}(E)/(-\log h)\ge\sigma$, and Theorem~\ref{thm:BFF}(a) yields $\sigma\le\udimm E$. Since $\sigma<\Bd(t,s)$ was arbitrary, $\udimm E\ge\Bd(t,s)$.

(b) Now Theorem~\ref{thm:frostman}(a) gives $c$, $r_0$ and $\mu_r$ for \emph{every} $r\in(0,r_0]$. The map $r\mapsto r^\beta$ is a bijection of $(0,r_0]$ onto $(0,r_0^\beta]$, so the same computation gives $\Capac^{\sigma,m}_{h,\theta}(E)\ge h^{-\sigma}/C$ for every $h\in(0,r_0^\beta]$. Therefore $\liminf_{h\to0}\log\Capac^{\sigma,m}_{h,\theta}(E)/(-\log h)\ge\sigma$, and Theorem~\ref{thm:BFF}(a) gives $\sigma\le\ldimm E$. Let $\sigma\uparrow\Bd(t,s)$.
\end{proof}

\begin{proof}[Proof of Theorem~\ref{thm:main}]
By Theorem~\ref{thm:BFF}(b) it suffices to prove $\udimm E\ge\Bd(\udimth E,\dimL E)$ and $\ldimm E\ge\Bd(\ldimth E,\dimL E)$. We prove the first; the second is identical, using Proposition~\ref{prop:pairs}(b) instead of (a).
Let $T:=\udimth E$. Since $\dimL E\le T\le d$, the number $\Bd(T,\dimL E)$ is defined. If $T=0$ then $\dimL E=0$, $\Bd(0,0)=0$ and there is nothing to prove, so assume $T>0$. Put $s_*:=\min\{\dimL E,m\}$.

\emph{Case $s_*=0$ (i.e.\ $\dimL E=0$).} Take $s=0$. For every $t\in(0,T)$, Proposition~\ref{prop:pairs}(a) gives $\udimm E\ge\Bd(t,0)$. Letting $t\uparrow T$ and using the continuity of $\Bd(\cdot,0)$ (Lemma~\ref{lem:B}) gives $\udimm E\ge\Bd(T,0)=\Bd(T,\dimL E)$.

\emph{Case $s_*>0$.} Let $0<s<s_*$. Then $s<m$, $s<\dimL E\le T$, so for every $t\in(s,T)$ Proposition~\ref{prop:pairs}(a) gives $\udimm E\ge\Bd(t,s)$. Letting $t\uparrow T$ and using continuity of $\Bd(\cdot,s)$,
\[
\udimm E\ge\Bd(T,s)\qquad\text{for every }s\in(0,s_*).
\]
\begin{itemize}[leftmargin=*]
\item If $\dimL E<m$, then $s_*=\dimL E$; letting $s\uparrow\dimL E$ and using the continuity of $\Bd$ on $\{0\le s\le t\le d,\ s<m\}$ (Lemma~\ref{lem:B}) gives $\udimm E\ge\Bd(T,\dimL E)$.
\item If $\dimL E\ge m$, then $s_*=m$ and, by Lemma~\ref{lem:B}, $\Bd(T,s)\ge s$ for all $s<m$; letting $s\uparrow m$ gives $\udimm E\ge m=\Bd(T,\dimL E)$.
\end{itemize}
In all cases $\udimm E\ge\Bd(T,\dimL E)$, which together with Theorem~\ref{thm:BFF}(b) proves the theorem. \qedhere
\end{proof}

% =====================================================================
\section{Packing dimension}\label{sec:packing}

Falconer and Howroyd deduced their bound for the packing dimension of projections from the one for the upper box dimension~\cite[Theorem~6]{FH}. Their argument also applies to Theorem~\ref{thm:main} with $\theta=1$, provided that the lower dimension is imposed on the right set. The argument passes to pieces $F\cap G$, with $G$ open, of a suitable compact set $F$, and the lower dimension of such a piece may be much smaller than that of $F$. The following lemma replaces $F\cap G$ by a neighbourhood built from the tree of Section~\ref{sec:proof-frostman}, which keeps the lower dimension.

\begin{lemma}[Tree neighbourhoods]\label{lem:treenbhd}
Let $F\subset\R^d$ be compact and let $0<s<\dimL F$. There is $\rho_*>0$ such that for every $x\in F$ and every $\rho\in(0,\rho_*]$ there is a compact set $A$ with
\[
F\cap B(x,\rho/4)\subset A\subset F\cap\cb x{2\rho}\qquad\text{and}\qquad \dimL A\ge s .
\]
\end{lemma}

\begin{proof}
We apply the construction of Section~\ref{sec:proof-frostman} to $F$ in place of $E$: fix $\alpha\in(s,\dimL F)$, let $c_L$, $\rho_L$ and $q$ be as in~\eqref{eq:cL} and~\eqref{eq:q} with $F$ in place of $E$, and put $\rho_*:=\rho_L/2$. Given $x\in F$ and $\rho\in(0,\rho_*]$, let $\rho_0:=\rho$, let $N_0$ be a maximal $\rho_0$-separated subset of $F$ containing $x$, and construct the nets $N_i$ and the maps $p_i$ as in Section~\ref{sec:proof-frostman}. By Lemma~\ref{lem:tree}(b), $\#\Ch(y,i)\ge q^s$ for every node $(y,i)$, so that $\#\Desc_j(y)\ge q^{s(j-i)}$ for $j\ge i$. Let $\Desc_n(x)$ be the set of level-$n$ descendants of the node $(x,0)$; since $p_n(y)=y$ for $y\in N_n$, we have $\Desc_n(x)\subset\Desc_{n+1}(x)$. Put
\[
A:=\overline{\textstyle\bigcup_{n\ge0}\Desc_n(x)} .
\]
By Lemma~\ref{lem:tree}(a), $A$ is a compact subset of $F\cap\cb x{\frac{16}{15}\rho}$.

Let $e\in F$ with $|e-x|<\rho/4$, and let $n\ge1$. The maximality of $N_n$ gives $w\in N_n$ with $|e-w|<\rho_n$, and $v:=\anc_1(w)$ satisfies, by Lemma~\ref{lem:tree}(a) and~\eqref{eq:geometric},
\[
|v-x|\le|v-w|+|w-e|+|e-x|<\tfrac{16}{15}\rho_1+\rho_1+\tfrac{\rho}{4}\le\tfrac{\rho}{15}+\tfrac{\rho}{16}+\tfrac{\rho}{4}<\tfrac{\rho}{2}.
\]
As in the proof of Lemma~\ref{lem:tree}(b), this implies $p_0(v)=x$, so $w\in\Desc_n(x)$. Letting $n\to\infty$ we get $e\in A$. Thus $F\cap B(x,\rho/4)\subset A$.

Let $z\in A$ and $0<r<R<4\rho$, and let $i\ge1$ be such that $4\rho_i\le R<4\rho_{i-1}$. Choose $n\ge i$ and $w\in\Desc_n(x)$ with $|w-z|<\rho_i$, and let $y:=\anc_i(w)$, which is a level-$i$ descendant of $(x,0)$. For $j\ge i$, the set $\Desc_j(y)$ is contained in $\Desc_j(x)\subset A$, is $\rho_j$-separated, has at least $q^{s(j-i)}$ points and, by Lemma~\ref{lem:tree}(a), lies within distance $\rho_i+\frac{16}{15}\rho_i+\frac{16}{15}\rho_i<4\rho_i\le R$ of $z$. If $r\ge\rho_i$, then $R/r<4q$, and $N_r(B(z,R)\cap A)\ge1\ge(4q)^{-s}(R/r)^s$. If $r<\rho_i$, let $j\ge i$ be such that $\rho_{j+1}\le r<\rho_j$. A set of diameter at most $r$ contains at most one point of $\Desc_j(y)$; since $\rho_j\le qr$ and $\rho_i>R/(4q)$,
\[
N_r\big(B(z,R)\cap A\big)\ge\#\Desc_j(y)\ge q^{s(j-i)}=\Big(\frac{\rho_i}{\rho_j}\Big)^{s}\ge(4q^2)^{-s}\Big(\frac Rr\Big)^{s}.
\]
Hence $\dimL A\ge s$.
\end{proof}

For a compact set $F\subset\R^d$ put
\[
t_F:=\inf\big\{\overline{\dim}_B(F\cap G):\ G\subset\R^d\text{ open},\ G\cap F\neq\emptyset\big\}.
\]
If $x\in F\cap G$ and $B(x,R)\subset G$ with $R$ small, the definition of $\dimL F$ gives $N_r(F\cap G)\ge N_r(F\cap B(x,R))\ge c\,(R/r)^\alpha$ for every $\alpha<\dimL F$ and all $r<R$; hence $\dimL F\le t_F$. Moreover $t_F\le\dim_PF$ by~\cite[Lemma~5]{FH}. In particular $\Bd(t_F,\dimL F)$ is defined.

\begin{proposition}\label{prop:packing}
Let $F\subset\R^d$ be compact. Then for $\gamma_{d,m}$-almost every $V\in G(d,m)$,
\[
\dim_PP_VF\ \ge\ \Bd\big(t_F,\ \dimL F\big).
\]
\end{proposition}

\begin{proof}
If $\dimL F=0$, then $\Bd(t_F,0)\le\Bd(\dim_PF,0)$, and the claim is~\cite[Theorem~6]{FH}. Assume $\dimL F>0$, let $0<s<\dimL F$, and let $\rho_*$ be given by Lemma~\ref{lem:treenbhd}. We use that $\Bd$ is nondecreasing in each variable.

Let $(G_k)_{k\ge1}$ be an enumeration of the open balls with rational centres and radii that intersect $F$. For each $k$ choose $x_k\in F\cap G_k$ and $\rho_k\in(0,\rho_*]$ with $\cb{x_k}{2\rho_k}\subset G_k$, and let $A_k$ be the set given by Lemma~\ref{lem:treenbhd}. Then $A_k\subset F\cap G_k$, $\dimL A_k\ge s$ and $\overline{\dim}_BA_k\ge\overline{\dim}_B(F\cap B(x_k,\rho_k/4))\ge t_F\ge s$. By Theorem~\ref{thm:main} with $\theta=1$ and the monotonicity of $\Bd$, there is a $\gamma_{d,m}$-null set $S_k$ such that
\[
\overline{\dim}_BP_VA_k\ \ge\ \Bd\big(\overline{\dim}_BA_k,\ \dimL A_k\big)\ \ge\ \Bd\big(\overline{\dim}_BA_k,\ s\big)\ \ge\ \Bd(t_F,s)\qquad(V\notin S_k).
\]
Let $V\notin\bigcup_kS_k$, and let $U\subset V$ be an open set that intersects $P_VF$. If $x\in F$ and $P_Vx\in U$, some $G_k$ contains $x$ and is contained in $P_V^{-1}(U)$; then $P_VA_k\subset P_VF\cap U$, so that $\overline{\dim}_B(P_VF\cap U)\ge\Bd(t_F,s)$. By~\cite[Lemma~5]{FH}, applied to the compact set $P_VF$, we get $\dim_PP_VF\ge\Bd(t_F,s)$. Finally let $s\uparrow\dimL F$: if $\dimL F<m$ we use the continuity of $\Bd$ (Lemma~\ref{lem:B}), and if $\dimL F\ge m$ we use $\Bd(t_F,s)\ge s$.
\end{proof}

Since $\dim_PP_VE\ge\dim_PP_VF$ whenever $F\subset E$, Proposition~\ref{prop:packing} gives, for every set $E\subset\R^d$ and almost every $V$, $\dim_PP_VE\ge\sup_F\Bd(t_F,\dimL F)$, the supremum being over the compact sets $F\subset E$ (take a sequence of such sets along which the supremum is approached). For sets that are homogeneous with respect to the upper box dimension this reads as follows.

\begin{corollary}\label{cor:homogeneous}
Let $E\subset\R^d$ be compact, and suppose that $\overline{\dim}_B(E\cap B(x,r))=\overline{\dim}_BE$ for all $x\in E$ and $r>0$. Then $\dim_PE=\overline{\dim}_BE$, and for $\gamma_{d,m}$-almost every $V$
\[
\dim_PP_VE\ \ge\ \Bd\big(\dim_PE,\ \dimL E\big).
\]
\end{corollary}

\begin{proof}
The hypothesis gives $t_E=\overline{\dim}_BE$, so $\overline{\dim}_BE=t_E\le\dim_PE\le\overline{\dim}_BE$. Now apply Proposition~\ref{prop:packing}.
\end{proof}

\begin{remark}\label{rem:padding}
In Proposition~\ref{prop:packing} the lower dimension is that of the same set $F$ whose local upper box dimensions are bounded below by $t_F$, and it cannot be replaced by the lower dimension of a larger set: Theorem~\ref{thm:main} has no analogue for packing dimension in terms of $\dim_PE$ and $\dimL E$. Let $0<t<d$ and $0<\sigma\le\Bd(t,0)$. Let $Z\subset\R^d$ be a compact set with $\dim_PZ=t$ and $\dim_PP_VZ=\Bd(t,0)$ for almost every $V$ (\cite[Example~2]{FH}), and let $C$ be a compact Ahlfors--David $\sigma$-regular set. For $n\ge1$ let $\{z_{n,j}\}_j$ be a maximal $2^{-n}$-separated subset of $Z$, and let $L_{n,j}\subset B(z_{n,j},2^{-n-1})$ be a similar copy of $C$ of diameter $2^{-n-2}$. Then $E:=Z\cup\bigcup_{n,j}L_{n,j}$ is compact, and $\dimL E\ge\sigma$: for $x\in E$ and small $R>0$, the ball $B(x,R)$ contains either a copy $L_{n,j}$ of diameter comparable to $R$, or the intersection of some $L_{n,j}$ with a ball centred in $L_{n,j}$ whose radius is comparable to $R$ and at most $\operatorname{diam}L_{n,j}$, and the regularity of $C$ applies. On the other hand, by the countable stability of packing dimension, $\dim_PE=t$ and, for almost every $V$,
\[
\dim_PP_VE=\max\Big\{\dim_PP_VZ,\ \sup_{n,j}\dim_PP_VL_{n,j}\Big\}\le\max\{\Bd(t,0),\sigma\}=\Bd(t,0),
\]
which is strictly smaller than $\Bd(t,\sigma)\le\Bd(\dim_PE,\dimL E)$. The copies $L_{n,j}$ raise the lower dimension of $E$ without changing any packing dimension. Unlike $\dim_H\mu$, which does not decrease when $\mu$ is restricted to a set of positive measure, the lower dimension is not inherited by subsets.
\end{remark}

\section*{Statement on the use of AI tools}
The idea of the proof of the projection results (Theorem~1.2 and
Section~5) is entirely the author's own. The author first obtained,
by means of dyadic decompositions, a version of the two-scale
Frostman lemma (Theorem~1.4) valid only for $s$ below a constant
depending on $E$. After several discussions with Claude (Anthropic),
the author improved it to the full range
$s<\dim_{\mathrm L}E$ presented here. Claude was also used to help
with the writing and grammar of the manuscript. The author has
reviewed all AI-assisted content and takes full responsibility for
the content of the article.

\section*{Funding}
This work was supported by FIS-2023-02725, singular structures in the
geometry of measures: decompositions, rigidity and rectifiability, CUP
E53C25001800001. The author was additionally partially supported by
grants PICT 2022-4875 (ANPCyT), PIP 202287/22 (CONICET), and PROICO 3-0720
``An\'alisis Real y Funcional. Ec. Diferenciales''.
\addtocontents{toc}{\protect\setcounter{tocdepth}{2}}

% =====================================================================

\end{document}